\documentclass[11pt]{amsart}

\usepackage{lmodern}
\usepackage{microtype}
\usepackage[english]{babel}
\usepackage{mathtools}
\usepackage{mathrsfs}
\usepackage{amssymb}
\usepackage{hyperref}
\usepackage[hyperpageref]{backref}
\usepackage[msc-links]{amsrefs}

\theoremstyle{plain}
\newtheorem{theorem}{Theorem}
\newtheorem{lemma}[theorem]{Lemma}

\DeclareMathOperator{\mre}{Re}

\begin{document}
\title{On the local embedding problem for $\mathscr{H}^p$}

\begin{abstract}
	We present a short function-theoretic proof that there is an absolute constant $A$ such that
	\[\sup_{\tau \in \mathbb{R}} \int_{\tau}^{\tau+1} \lvert f(1/2+it)\rvert^p \,dt \leq A \lim_{T\to\infty} \frac{1}{2T} \int_{-T}^T \lvert f(it) \rvert^p \,dt\]
	for every $2 \leq p < \infty$ and every Dirichlet polynomial $f(s) = \sum_{n=1}^N a_n n^{-s}$. The proof uses standard techniques such as Cole--Gamelin-type pointwise estimates, a Hilbert-type inequality, and Poisson integrals on polydiscs. The new idea at the crux of the proof is a chain rule based on the identity $\log n = \sum_{k \mid n} \Lambda(k)$ for the von Mangoldt function.
\end{abstract}

\date{\today}

\subjclass{Primary 30B50. Secondary 30H10, 42B30.}

\thanks{The authors are supported by Grant 354537 of the Research Council of Norway.}

\author{Viktor Andersson}
\address{Department of Mathematical Sciences, Norwegian University of Science and Technology (NTNU), 7491 Trondheim, Norway}
\email{viktor.andersson@ntnu.no}

\author{Ole Fredrik Brevig}
\address{Department of Mathematical Sciences, Norwegian University of Science and Technology (NTNU), 7491 Trondheim, Norway}
\email{ole.brevig@ntnu.no}

\maketitle

\section{Introduction}

A Dirichlet polynomial is a function of the form $f(s) = \sum_{n=1}^N a_n n^{-s}$. The purpose of this paper is to present a short proof of the following result. 
\begin{theorem} \label{thm:localemb}
	There is an absolute constant $A$ such that
	\begin{equation} \label{eq:localemb}
		\sup_{\tau \in \mathbb{R}} \int_{\tau}^{\tau+1} \lvert f(1/2+it)\rvert^p \,dt \leq A \lim_{T\to\infty} \frac{1}{2T} \int_{-T}^T \lvert f(it) \rvert^p \,dt
	\end{equation}
	for every Dirichlet polynomial $f$ and every $2 \leq p < \infty$. 
\end{theorem}

Our argument shows that one may take $A = 37 \pi$ in \eqref{eq:localemb}, but we have made no effort to optimize this value.

If $\|f\|_{\mathscr{H}^p}^p$ denotes the limit on the right-hand side of \eqref{eq:localemb}, then  $\|\cdot\|_{\mathscr{H}^p}$ defines a norm on the linear space of Dirichlet polynomials when $1 \leq p < \infty$. The completion of the set of Dirichlet polynomials in this norm is the Hardy space of Dirichlet series $\mathscr{H}^p$, whose elements are Dirichlet series that converge absolutely in the half-plane $\mathbb{C}_{1/2} = \{s=\sigma+it\,:\, \sigma>1/2\}$.

The estimate in Theorem~\ref{thm:localemb} is known as the \emph{local embedding}, because it embeds $\mathscr{H}^p$ into the uniformly local Hardy space of $\mathbb{C}_{1/2}$. The case $p=2$ is due to Hedenmalm, Lindqvist, and Seip~\cite{HLS1997}, and it extends to even integers $p$ by the power trick. The question of whether \eqref{eq:localemb} holds for general $p$ was popularized by Saksman and Seip (see~\cite{SS2009}*{Question~2} and~\cite{SS2016}*{Problem~2.1}). It is also discussed in the monograph of Queff\'{e}lec and Queff\'{e}lec~\cite{QQ2020}*{Sections~6.5~and~8.10}. Harper~\cite{Harper2020} showed that the local embedding fails for $0<p<2$. Theorem~\ref{thm:localemb} has off-the-shelf applications to Carleson measures (see~\cite{OS2012}*{Theorem~4}) and to composition operators (see~\cite{BB2019}*{Theorem~3}).

Our proof of Theorem~\ref{thm:localemb} is function-theoretic, apart from one elementary number-theoretic input that goes back to Chebyshev: If
\[\psi(x) = \sum_{n\leq x} \Lambda(n),\]
where $\Lambda$ is the von Mangoldt function, then there is a constant $C$ such that $\psi(x) \leq Cx$ for all $x\geq1$. Throughout, $C$ denotes the smallest such constant. Rosser and Schoenfeld~\cite{RS1962}*{Theorem~12} proved that the maximum of $x^{-1}\psi(x)$ is attained at $x=113$, so $C=1.0388205\ldots$. We note that certain basic arithmetic properties of the von Mangoldt function nevertheless lie at the heart of our argument.

It will be convenient to fix the Poisson kernel
\begin{equation} \label{eq:poisson}
	\omega(t) = \frac{1}{\pi} \frac{1/2}{(1/2)^2+t^2}
\end{equation}
and to write $f(+\infty)$ for the constant term of the Dirichlet polynomial $f$. We shall recast the local embedding as a Littlewood--Paley-esque inequality.

\begin{lemma} \label{lem:main}
	Fix $2 \leq p < \infty$. If $f$ is a Dirichlet polynomial, then 
	\[\int_{1/2}^\infty \int_{-\infty}^\infty \Delta \lvert f(\sigma+it)\rvert^p \,(\sigma-1/2)\,\omega(t)\,dt\,d\sigma \leq 32C \left(\|f\|_{\mathscr{H}^p}^p-\lvert f(+\infty)\rvert^p\right).\]
\end{lemma}

There is nothing special about the weight $\omega$. Any continuous, nonnegative, and even function in $L^1(\mathbb{R})$ that is decreasing on $[0,\infty)$ would work (and yield a different constant), but this choice simplifies certain computations in the proof. One can easily obtain Theorem~\ref{thm:localemb} with $A = \pi(3+32C)$ from Lemma~\ref{lem:main} and Green's theorem.

The reason it is preferable to work with the Littlewood--Paley formulation is that in the half-plane $\mathbb{C}_{1/2}$, we have uniform pointwise estimates on $\lvert f(s)\rvert$ in terms of $\mre{s}$ and $\|f\|_{\mathscr{H}^p}$ for all Dirichlet polynomials (see e.g.~\cite{CG1986}). This is not the case on the line $\mre{s}=1/2$. The use of pointwise estimates also explains the requirement $p \geq 2$, since
\begin{equation} \label{eq:delta}
	\Delta \lvert f(s)\rvert^p = p^2 \lvert f(s) \rvert^{p-2} \lvert f'(s) \rvert^2,
\end{equation}
and such estimates can only be brought to bear on the first factor if $p-2 \geq 0$.

\subsection*{Organization} This paper consists of three sections. Section~\ref{sec:3lem} contains some well-known preliminaries and three simple lemmas with their proofs. In Section~\ref{sec:main}, we apply these results to prove Lemma~\ref{lem:main} and then use Green's theorem to reduce Theorem~\ref{thm:localemb} to Lemma~\ref{lem:main}.

\subsection*{AI disclosure} An initial proof of Theorem~\ref{thm:localemb} was found by GPT-6.2 Astra. This proof contained the key idea of applying Lemma~\ref{lem:pest} to a two-variable function similar to \eqref{eq:phi}. The authors distilled and simplified the proof to its present form through extensive dialogue with Claude Fable~5.2.

\subsection*{Related work} A version of Theorem~\ref{thm:localemb} with a constant that depends on $p$ was recently announced in a preprint by Chen, Fang, Guo, Hou, Shao, and Zhou~\cite{CFGHSZ2026}. Their argument takes a very different route and is longer by an order of magnitude. They stay on the line $\mre{s}=1/2$ and argue using duality. The main term is handled probabilistically, while the remaining terms are estimated using discrete harmonic analysis.

By comparison, our function-theoretic proof works directly with $f$ and immediately passes to the half-plane $\mathbb{C}_{1/2}$. The main tools in our argument have all been well known for at least a decade. We find it somewhat surprising, and perhaps contrary to expectations, that no new theory is required.

The two proofs also differ in their number-theoretic input. We only use the Chebyshev bound $\psi(x) \leq Cx$, while the proof of~\cite{CFGHSZ2026}*{Proposition~4.3} uses a quantitative form of the prime number theorem. Our argument extends to Beurling primes in the sense of~\cite{BKP2024} that satisfy $\psi(x) = O(x)$ and $N(x) = O(x)$, where $N$ counts the corresponding Beurling integers, with a constant $A$ that depends only on the implied constants.

\section{Three lemmas} \label{sec:3lem}
We begin, as one often does in this business, with the Bohr lift. For $z = (z_1,z_2,z_3,\ldots)$ in $\mathbb{C}^\infty$, let $z(n)$ denote the completely multiplicative function defined by $z(p_j)=z_j$ for the increasing sequence of prime numbers $(p_j)_{j\geq1}$. The Bohr lift of the Dirichlet polynomial $f(s) = \sum_{n=1}^N a_n n^{-s}$ is 
\[F(z) = \sum_{n=1}^N a_n z(n).\]
We think of $F$ as a function on $\mathbb{C}^\infty$, but emphasize that there is an integer $d=d(f)$ such that $F$ is simply an analytic polynomial in the variables $z_1,z_2,\ldots,z_d$. For general results we need uniform estimates in $d$.

Let $\mathbb{T}$ denote the unit circle in the complex plane. The Bohr lift extends to an isometric isomorphism from $\mathscr{H}^p$ to a subspace of $L^p(\mathbb{T}^\infty)$, so that
\begin{equation} \label{eq:bohrlift}
	\|f\|_{\mathscr{H}^p}^p = \int_{\mathbb{T}^\infty} \lvert F(\chi)\rvert^p \,dm_\infty(\chi).
\end{equation}
Here $m_\infty$ is the Haar measure on $\mathbb{T}^\infty$ or, equivalently, the infinite product measure generated by the normalized Lebesgue arc length measure on the unit circle (see e.g.~\cite{QQ2020}*{Theorem~6.5.2} or \cite{SS2009}*{Section~3}). 

The first preliminary result is the following pointwise bound, where we let $\mathbb{D}$ denote the unit disc in the complex plane.

\begin{lemma} \label{lem:pest}
	Fix $2\leq p < \infty$ and a point $z$ in $\mathbb{D}^\infty \cap \ell^2$. If $F$ and $G$ are analytic polynomials in an arbitrary number of complex variables, then
	\[\lvert F(z) \rvert^{p-2} \, \lvert G(z) \rvert^2 \leq \prod_{j=1}^\infty \frac{1}{1-\lvert z_j\rvert^2}\int_{\mathbb{T}^\infty} \lvert F(\chi) \rvert^{p-2} \,\lvert G(\chi) \rvert^2 \,dm_\infty(\chi).\]
\end{lemma}

\begin{proof}
	By a standard iterative argument (see~\cite{CG1986}*{Section~8}), it is sufficient to establish this bound for polynomials of one complex variable. If $F$ does not vanish in $\mathbb{D}$, this is the classical $H^2(\mathbb{D})$ pointwise bound applied to $F^{(p-2)/2} G$. If $F$ vanishes in $\mathbb{D}$, use the F.~Riesz factorization and that $p-2 \geq0$.
\end{proof}

If $F=G$, then Lemma~\ref{lem:pest} reduces to the standard Cole--Gamelin estimate~\cite{CG1986}, which is valid for $0<p<\infty$. If we set $\mathfrak{p}^{-s} = (2^{-s},3^{-s},5^{-s},\ldots)$ for $s=\sigma+it$, then we recover the Dirichlet polynomial from its Bohr lift by 
\[f(s) = F(\mathfrak{p}^{-s}).\]
The point $\mathfrak{p}^{-s}$ is in $\mathbb{D}^\infty \cap \ell^2$ if and only if $\sigma>1/2$, and in this case the infinite product on the right-hand side of Lemma~\ref{lem:pest} becomes nothing other than $\zeta(2\sigma)$. The Cole--Gamelin estimate reads in this case
\begin{equation} \label{eq:CG}
	\lvert f(s) \rvert^p \leq \zeta(2\sigma) \|f\|_{\mathscr{H}^p}^p.
\end{equation}

The second preliminary result is a Hilbert-type inequality. The corresponding local embedding for the Hilbert space $\mathscr{H}_w$ with $w_n = \Lambda(n)$ is due to Olsen~\cite{Olsen2011}*{Theorem~1 and Example~3}, but we include a short proof of our version for completeness and because it gives an explicit constant.

Recall that $\omega$ is the Poisson kernel \eqref{eq:poisson} and that $C$ is the smallest constant such that $\psi(x) \leq C x$ for $x\geq1$.

\begin{lemma} \label{lem:hilbert}
	If $(c_k)_{k\geq1}$ is a finite sequence of complex numbers, then
	\[\int_{-\infty}^\infty \left\lvert \sum_{k=1}^\infty \Lambda(k)\, c_k\, k^{-1/2-it} \right\rvert^2 \omega(t)\,dt \leq 4C \sum_{k=1}^\infty \Lambda(k)\, \lvert c_k\rvert^2.\]
\end{lemma}

\begin{proof}
	Since $\omega$ is a Poisson kernel, we have $\int_{-\infty}^\infty e^{-iut}\,\omega(t)\,dt = e^{-\lvert u\rvert/2}$ for every real number $u$. Expanding the square, we find that
	\[\int_{-\infty}^\infty \left\lvert \sum_{k=1}^\infty \Lambda(k)\, c_k\, k^{-1/2-it} \right\rvert^2 \omega(t)\,dt = \sum_{j=1}^\infty \sum_{k=1}^\infty \frac{\Lambda(j) \Lambda(k)\, c_j \overline{c_k}}{\max(j,k)}.\]
	Since $1/\max(j,k) = \int_{\max(j,k)}^\infty x^{-2}\,dx$, the right-hand side is equal to
	\[\int_1^\infty \Bigg\lvert \sum_{k\leq x} \Lambda(k)\, c_k\Bigg\rvert^2 \frac{dx}{x^2} \leq \int_1^\infty \Bigg(\sum_{k\leq x} \frac{\Lambda(k)}{\sqrt{k}}\Bigg) \Bigg(\sum_{k\leq x} \Lambda(k) \sqrt{k}\, \lvert c_k\rvert^2\Bigg) \frac{dx}{x^2},\]
	by the usual use of the Cauchy--Schwarz inequality. Summation by parts and the Chebyshev bound $\psi(x)\leq Cx$ yield
	\[\sum_{k\leq x} \frac{\Lambda(k)}{\sqrt{k}} = \frac{\psi(x)}{\sqrt{x}} + \frac{1}{2} \int_1^x \frac{\psi(y)}{y^{3/2}}\,dy \leq 2C\sqrt{x}\]
	for $x\geq1$. We insert this estimate and interchange the order of summation and integration. Since $\sqrt{k} \int_k^\infty x^{-3/2}\,dx = 2$, we obtain the stated bound.
\end{proof}

The third preliminary result concerns Poisson integrals on polydiscs. If $\beta>0$ and if the prime factors of $m$ and $n$ are among $p_1,p_2,\ldots,p_d$, then
\begin{equation} \label{eq:gcdpoisson}
	\left(\frac{\gcd(m,n)}{\sqrt{mn}}\right)^{2\beta} = \int_{\mathbb{T}^\infty} \xi(m) \overline{\xi(n)} \prod_{j=1}^d \frac{1-p_j^{-2\beta}}{\lvert 1-p_j^{-\beta}\xi_j\rvert^2}\,dm_\infty(\xi).
\end{equation}
The identity \eqref{eq:gcdpoisson} can be extracted from the work of Aistleitner, Berkes, and Seip~\cite{ABS2015}*{Lemma~1} (see also Pushnitski~\cite{Pushnitski2024}*{Section~4.4}), or it can be verified by a direct calculation.

\begin{lemma} \label{lem:poisson}
	Suppose that $2 \leq p < \infty$. If $G(z) = \sum_{n=1}^N b_n\, z(n)$, then
	\[\int_{\mathbb{T}^\infty} \lvert G(\chi)\rvert^{p-2} \sum_{m=1}^N \sum_{n=1}^N b_m \overline{b_n} \left(\frac{\gcd(m,n)}{\sqrt{mn}}\right)^{2\beta} \chi(m)\overline{\chi(n)}\,dm_\infty(\chi) \leq \|G\|_{L^p(\mathbb{T}^\infty)}^p\]
	for every $\beta\geq0$, with equality for $\beta=0$.
\end{lemma}

\begin{proof}
	Equality for $\beta=0$ is clear, since the double sum then equals $\lvert G(\chi)\rvert^2$. Suppose therefore that $\beta>0$ and let $d$ be such that $G$ is a polynomial in the variables $\chi_1,\chi_2,\ldots,\chi_d$. Inserting \eqref{eq:gcdpoisson} into the left-hand side of the stated inequality, we find that the left-hand side equals
	\begin{equation} \label{eq:dint}
		\int_{\mathbb{T}^\infty} \lvert G(\chi)\rvert^{p-2} \int_{\mathbb{T}^\infty} \lvert G(\chi \xi) \rvert^2 \prod_{j=1}^d \frac{1-p_j^{-2\beta}}{\lvert 1-p_j^{-\beta}\xi_j\rvert^2}\,dm_\infty(\xi)\,dm_\infty(\chi),
	\end{equation}
	where $\chi \xi = (\chi_1 \xi_1, \chi_2 \xi_2, \ldots)$. To estimate this, we use that
	\[\int_{\mathbb{T}^\infty} \lvert G(\chi)\rvert^{p-2} \lvert G(\chi \xi) \rvert^2\,dm_\infty(\chi) \leq \|G\|_{L^p(\mathbb{T}^\infty)}^{p-2} \left(\int_{\mathbb{T}^\infty} \lvert G(\chi \xi) \rvert^p\,dm_\infty(\chi)\right)^{2/p}\]
	by H\"older's inequality with exponents $p/(p-2)$ and $p/2$, which requires that $p\geq2$. By rotational invariance, the right-hand side equals $\|G\|_{L^p(\mathbb{T}^\infty)}^p$. We change the order of integration in \eqref{eq:dint}, then use this bound and that the Poisson kernel is nonnegative and has mean $1$ to obtain the stated inequality.
\end{proof}

The requirement $p \geq 2$ is essential in Lemma~\ref{lem:poisson}. If $0<p<2$, then H\"older's inequality is reversed, and the same proof shows that the inequality in Lemma~\ref{lem:poisson} holds in the reverse direction.

\section{Proof of Lemma~\ref{lem:main} and Theorem~\ref{thm:localemb}} \label{sec:main}
Let $f(s) = \sum_{n=1}^N a_n n^{-s}$ be a Dirichlet polynomial. We will establish Lemma~\ref{lem:main} by estimating the inner integral for each $1/2<\sigma<\infty$ separately, and then integrating the resulting bound. Let us try to explain the main idea. A naive approach is to use \eqref{eq:delta} and the pointwise bound \eqref{eq:CG} to remove the factor $\lvert f(\sigma+it) \rvert^{p-2}$, and then to estimate the resulting integral by 
\begin{equation} \label{eq:hilbert}
	\int_{-\infty}^\infty \lvert f'(\sigma+it) \rvert^2 \,\omega(t) \,dt \leq 4 \sum_{n=2}^N \lvert a_n \rvert^2 (\log{n})^2\, n^{1-2\sigma},
\end{equation}
which is a different Hilbert-type inequality (see e.g.~\cite{Brevig2024}). It can be proved as in the proof of Lemma~\ref{lem:hilbert}, using the trivial estimate $\sum_{n\leq x} 1 \leq x$ in place of $\psi(x) \leq Cx$. Using the estimate $(\sigma-1/2)\,\zeta(2\sigma) \leq \sigma$ to bound the $\sigma$-integral, then using that $n \leq N$ and $\|f\|_{\mathscr{H}^2} \leq \|f\|_{\mathscr{H}^p}$, we obtain
\[\int_{1/2}^\infty \int_{-\infty}^\infty \Delta \lvert f(\sigma+it)\rvert^p \,(\sigma-1/2)\,\omega(t)\,dt\,d\sigma \leq p^2 \left(1+(\log{N})^{1-2/p}\right) \|f\|_{\mathscr{H}^p}^p.\]
This bound is uniform in $N$ only when $p=2$. The naive approach would succeed if $f'$ behaved like a function in $\mathscr{H}^2$, but its coefficients are $-a_n \log{n}$ and the Hilbert-type inequality charges $(\log{n})^2$ for each of them.

The von Mangoldt function allows us to do better. It enters through the identity
\[\log{n} = \sum_{k \mid n} \Lambda(k),\]
which shows that
\begin{equation} \label{eq:vM}
	f'(s) = -\sum_{n=1}^\infty (\log{n}) a_n n^{-s} = -\sum_{k=1}^\infty \Lambda(k) k^{-s} \sum_{m=1}^\infty a_{km} m^{-s}.
\end{equation}
It may be beneficial to think of this identity as the chain rule on prime powers. Lemma~\ref{lem:hilbert} is a local embedding adapted to sums of this form. It charges $\Lambda(k)$ for the $k$th term, where the inequality \eqref{eq:hilbert} would charge $\Lambda(k)^2$. The price to pay is that the inner sums in \eqref{eq:vM} depend on $s$. They must therefore be bounded pointwise together with $\lvert f(s) \rvert^{p-2}$, which is the purpose of Lemma~\ref{lem:pest}. Lemma~\ref{lem:poisson} will enter at the end to finish the argument.

For $\alpha \geq 0$, we write $f_\alpha(s) = f(s+\alpha)$ for the horizontal translation of $f$. The key estimate is the following inequality of Hardy--Stein type.

\begin{lemma} \label{lem:HS}
	Fix $2 \leq p < \infty$. If $\sigma>1/2$ and $\alpha = (\sigma-1/2)/2$, then
	\[(\sigma-1/2) \int_{-\infty}^\infty \lvert f(\sigma+it)\rvert^{p-2} \, \lvert f'(\sigma+it)\rvert^2 \,\omega(t)\,dt \leq -\frac{4C}{p} \frac{d}{d\alpha} \|f_\alpha\|_{\mathscr{H}^p}^p\]
	for every Dirichlet polynomial $f$.
\end{lemma}

\begin{proof}
Write $f(s) = \sum_{n\geq1} a_n n^{-s}$. Since $\sigma=1/2+2\alpha$, we have
\begin{equation} \label{eq:shiftshift}
	\lvert f(\sigma+it)\rvert^{p-2} \, \lvert f'(\sigma+it)\rvert^2 = \lvert f_\alpha(1/2+\alpha+it)\rvert^{p-2} \, \lvert f_\alpha'(1/2+\alpha+it)\rvert^2,
\end{equation}
and we can use a pointwise bound since $\alpha>0$. Placing $1/2+\alpha$ at the midpoint between $1/2$ and $\sigma$ is a device that goes back at least to Hardy and Littlewood (see e.g.~\cite{HL1932}*{p.~407}). 

In view of \eqref{eq:vM}, we introduce the two-variable function
\begin{equation} \label{eq:phi}
	\varphi(s,w) = - \sum_{k=1}^\infty \Lambda(k) k^{-w} \sum_{m=1}^\infty a_{km} m^{-s}.
\end{equation}
The plan is now to use a pointwise bound with respect to the variable $s$ and to keep $w$ free. Let $\varphi_\alpha$ denote the two-variable function obtained in the same way from $f_\alpha$ instead of $f$, so that $\varphi_\alpha(s,w) = \varphi(s+\alpha,w+\alpha)$ and $f_\alpha'(s) = \varphi_\alpha(s,s)$. Continuing from \eqref{eq:shiftshift}, we now write $F_\alpha$ for the Bohr lift of $f_\alpha$ and $\Phi_\alpha(\,\cdot\,,w)$ for the Bohr lift of $\varphi_\alpha(\,\cdot\,,w)$ for fixed $w$. For each fixed $t$, we set $w=1/2+\alpha+it$ and note that
\[F_\alpha(\mathfrak{p}^{-w}) = f(\sigma+it) \qquad \text{and} \qquad \Phi_\alpha(\mathfrak{p}^{-w},w) = f'(\sigma+it).\]
Using Lemma~\ref{lem:pest} with $F=F_\alpha$ and $G = \Phi_\alpha(\,\cdot\,,w)$ at the point $z=\mathfrak{p}^{-w}$, we can then bound
\[\lvert f(\sigma+it)\rvert^{p-2} \, \lvert f'(\sigma+it)\rvert^2 \leq \zeta(1+2\alpha) \int_{\mathbb{T}^\infty} \lvert F_\alpha(\chi)\rvert^{p-2} \, \lvert \Phi_\alpha(\chi,w)\rvert^2 \,dm_\infty(\chi).\]
Since $\sigma-1/2 = 2\alpha$, we obtain from Fubini's theorem that
\begin{multline*}
	(\sigma-1/2)\int_{-\infty}^\infty \lvert f(\sigma+it)\rvert^{p-2} \, \lvert f'(\sigma+it)\rvert^2 \,\omega(t)\,dt \\ \leq 2\alpha\, \zeta(1+2\alpha) \int_{\mathbb{T}^\infty} \lvert F_\alpha(\chi)\rvert^{p-2} \int_{-\infty}^\infty \lvert \Phi_\alpha(\chi,1/2+\alpha+it)\rvert^2 \omega(t)\,dt \,dm_\infty(\chi).
\end{multline*}
The inner integral can be estimated using Lemma~\ref{lem:hilbert}. For $F(\chi) = \sum_{n\geq1} a_n\, \chi(n)$ and $k\geq1$, let $\mathbf{Q}_k$ denote the operator that divides out the factor $k$, so that
\[\mathbf{Q}_k F(\chi) = \sum_{m=1}^\infty a_{km}\, \chi(m).\]
Using Lemma~\ref{lem:hilbert} with $c_k = k^{-\alpha}\, \mathbf{Q}_k F_\alpha(\chi)$, we obtain
\[\int_{-\infty}^\infty \lvert \Phi_\alpha(\chi,1/2+\alpha+it)\rvert^2 \,\omega(t)\,dt \leq 4C\sum_{k=1}^\infty \Lambda(k)\, k^{-2\alpha} \lvert \mathbf{Q}_k F_\alpha(\chi)\rvert^2.\]
Since $\Lambda(1)=0$, we may use the bound $k^{-2\alpha} \leq 4^{-\alpha}$ for $k\geq2$ to extract this factor from the sum. We pair it with $2\alpha\,\zeta(1+2\alpha)$ from the pointwise bound, to get
\[2\alpha\,\zeta(1+2\alpha)\, 4^{-\alpha} \leq 1\]
for $\alpha>0$ by a standard estimate. Combining everything so far, we get
\begin{equation} \label{eq:sofar}
	\begin{split}
		(\sigma-1/2) \int_{-\infty}^\infty \lvert f(\sigma+it)\rvert^{p-2} \,\lvert f'(\sigma+it)\rvert^2 \,\omega(t)\,dt\qquad\qquad\qquad\qquad \\ \qquad\qquad\qquad\leq 4C \sum_{k=1}^\infty \Lambda(k) \int_{\mathbb{T}^\infty} \lvert F_\alpha(\chi)\rvert^{p-2} \lvert \mathbf{Q}_k F_\alpha(\chi) \rvert^2\,dm_\infty(\chi).
	\end{split}
\end{equation}
All that remains is to handle the right-hand side of \eqref{eq:sofar}. The von Mangoldt function enters for the second time, now through the identity
\[\log\gcd(m,n) = \sum_{\substack{k \mid m \\ k \mid n}} \Lambda(k),\]
which allows us to write
\begin{equation}\label{eq:gcd}
    \sum_{k=1}^\infty \Lambda(k)\, \lvert \mathbf{Q}_k F_\alpha(\chi)\rvert^2 = \sum_{m=1}^\infty \sum_{n=1}^\infty \frac{a_m \overline{a_n}}{(mn)^\alpha}\, \log\gcd(m,n)\, \chi(m)\overline{\chi(n)}.
\end{equation}
The idea is now to notice that
\[\frac{d}{d\alpha} \lvert F_\alpha(\chi) \rvert^p = p \lvert F_\alpha(\chi) \rvert^{p-2} \mre{F'_\alpha(\chi) \overline{F_\alpha(\chi)}},\]
where $F_\alpha'$ denotes the Bohr lift of $f_\alpha'$. This leads us to write
\[\log\gcd(m,n) = \frac{\log{m}+\log{n}}{2} - \log\frac{\sqrt{mn}}{\gcd(m,n)}.\]
Using this with \eqref{eq:gcd} and \eqref{eq:bohrlift}, we find that
\[\sum_{k=1}^\infty \Lambda(k) \int_{\mathbb{T}^\infty} \lvert F_\alpha(\chi)\rvert^{p-2} \lvert \mathbf{Q}_k F_\alpha(\chi) \rvert^2\,dm_\infty(\chi) = -\frac{1}{p}\frac{d}{d\alpha} \|f_\alpha\|_{\mathscr{H}^p}^p + R_\alpha,\]
where the remainder term is
\[R_\alpha = -\int_{\mathbb{T}^\infty} \lvert F_\alpha(\chi)\rvert^{p-2} \sum_{m=1}^\infty \sum_{n=1}^\infty \frac{a_m \overline{a_n}}{(mn)^\alpha}\, \log\frac{\sqrt{mn}}{\gcd(m,n)}\, \chi(m)\overline{\chi(n)} \,dm_\infty(\chi).\]
What remains is to show that $R_\alpha \leq 0$.

The logarithm of $\sqrt{mn}/\gcd(m,n)$ points us towards the Poisson kernel and Lemma~\ref{lem:poisson}. Let $P_\alpha(\beta)$ denote the left-hand side in Lemma~\ref{lem:poisson} with $b_n = a_n n^{-\alpha}$. By differentiating under the integral sign, we find that $P_\alpha'(0) = 2R_\alpha$, with the derivative taken from the right. By Lemma~\ref{lem:poisson}, the function $P_\alpha$ attains its maximum on $[0,\infty)$ at $\beta=0$, so $P_\alpha'(0) \leq 0$. Hence $R_\alpha \leq 0$, which in combination with \eqref{eq:sofar} yields the stated estimate.
\end{proof}

We can now obtain our two main results.

\begin{proof}[Proof of Lemma~\ref{lem:main}]
We multiply both sides of the estimate in Lemma~\ref{lem:HS} by $p^2$ and integrate over $1/2<\sigma<\infty$. Using \eqref{eq:delta} and $d\sigma = 2\,d\alpha$, we get
\begin{multline*}
	\int_{1/2}^\infty \int_{-\infty}^\infty \Delta \lvert f(\sigma+it)\rvert^p \,(\sigma-1/2)\,\omega(t)\,dt\,d\sigma \\ \leq -8Cp \int_0^\infty \frac{d}{d\alpha} \|f_\alpha\|_{\mathscr{H}^p}^p \,d\alpha = 8Cp \left(\|f\|_{\mathscr{H}^p}^p-\lvert f(+\infty)\rvert^p\right).
\end{multline*}
In the final equality, we used that $\|f_\alpha\|_{\mathscr{H}^p}^p \to \lvert f(+\infty) \rvert^p$ as $\alpha \to \infty$. This is the stated estimate if $2 \leq p < 4$. If $4 \leq p < \infty$, we use the power trick: choose a positive integer $k$ such that $q=p/k$ satisfies $2 \leq q < 4$, and apply what we have just proved to $f^k$ and $q$, noting that $\lvert f \rvert^p = \lvert f^k \rvert^q$.
\end{proof}

The power trick is only used to get a constant that does not depend on $p$ in Lemma~\ref{lem:main} and, consequently, in Theorem~\ref{thm:localemb}.

\begin{proof}[Proof of Theorem~\ref{thm:localemb}]
We first establish that
\begin{equation} \label{eq:halfplane}
	\int_{-\infty}^\infty \lvert f(1/2+it)\rvert^p \,\omega(t)\,dt \leq (3+32C)\, \|f\|_{\mathscr{H}^p}^p
\end{equation}
for every Dirichlet polynomial $f$ and every $2 \leq p < \infty$. A routine application of Green's theorem with
\[u(s) = \lvert f(s)\rvert^p \qquad \text{and} \qquad v(s) = \frac{\sigma-1/2}{(\sigma-1/2)^2+t^2+1/4}, \]
yields
\begin{equation} \label{eq:green}
	2\pi \int_{-\infty}^\infty \lvert f(1/2+it)\rvert^p \,\omega(t)\,dt = \int_{1/2}^\infty \int_{-\infty}^\infty \big(v\, \Delta u - u\, \Delta v\big)\,dt\,d\sigma.
\end{equation}
For the first term on the right-hand side of \eqref{eq:green}, we use that $\Delta u \geq 0$ by \eqref{eq:delta}, that $v \leq 2\pi(\sigma-1/2)\,\omega$, and Lemma~\ref{lem:main} to get
\[\int_{1/2}^\infty \int_{-\infty}^\infty v\, \Delta u \,dt\,d\sigma \leq 64\pi C \|f\|_{\mathscr{H}^p}^p.\]
For the second term, we use that $-\Delta v \geq0$, the pointwise bound \eqref{eq:CG}, and the estimate $(\sigma-1/2)\,\zeta(2\sigma) \leq \sigma$. Computing the resulting integral, we get
\[-\int_{1/2}^\infty \int_{-\infty}^\infty u\, \Delta v \,dt\,d\sigma \leq 6\pi\, \|f\|_{\mathscr{H}^p}^p.\]
Inserting these two estimates into \eqref{eq:green} and dividing by $2\pi$, we obtain \eqref{eq:halfplane}.

We can now finish the proof of Theorem~\ref{thm:localemb}. The $\mathscr{H}^p$ norm is invariant under vertical translations, so it is sufficient to consider $\tau=-1/2$. Since $\omega(t) \geq 1/\pi$ for $\lvert t \rvert \leq 1/2$, we see from \eqref{eq:halfplane} that
\[\int_{-1/2}^{1/2} \lvert f(1/2+it)\rvert^p\,dt \leq \pi (3+32C)\, \|f\|_{\mathscr{H}^p}^p,\]
which is the stated estimate with $A=\pi(3+32C)$.
\end{proof}

\bibliography{locemb}

\begin{bibdiv}
\begin{biblist}

\bib{ABS2015}{article}{
      author={Aistleitner, Christoph},
      author={Berkes, Istv\'an},
      author={Seip, Kristian},
       title={G{CD} sums from {P}oisson integrals and systems of dilated
  functions},
        date={2015},
     journal={J. Eur. Math. Soc. (JEMS)},
      volume={17},
      number={6},
       pages={1517\ndash 1546},
      review={\MR{3353808}},
}

\bib{BB2019}{article}{
      author={Bayart, Fr\'ed\'eric},
      author={Brevig, Ole~Fredrik},
       title={Composition operators and embedding theorems for some function
  spaces of {D}irichlet series},
        date={2019},
     journal={Math. Z.},
      volume={293},
      number={3-4},
       pages={989\ndash 1014},
      review={\MR{4024574}},
}

\bib{Brevig2024}{article}{
      author={Brevig, Ole~Fredrik},
       title={The best constant in a {H}ilbert-type inequality},
        date={2024},
     journal={Expo. Math.},
      volume={42},
      number={1},
       pages={Paper No. 125530, 11},
      review={\MR{4674566}},
}

\bib{BKP2024}{article}{
      author={Broucke, Frederik},
      author={Kouroupis, Athanasios},
      author={Perfekt, Karl-Mikael},
       title={A note on {B}ohr's theorem for {B}eurling integer systems},
        date={2024},
     journal={Math. Ann.},
      volume={389},
      number={4},
       pages={4319\ndash 4333},
      review={\MR{4768727}},
}

\bib{CFGHSZ2026}{article}{
      author={Chen, Bonan},
      author={Fang, Xiang},
      author={Guo, Feng},
      author={Hou, Shengzhao},
      author={Shao, Yizhou},
      author={Zhou, Qi},
       title={The local embedding problem for {H}ardy spaces of {D}irichlet
  series},
        date={2026},
     journal={arXiv:2609.11560},
}

\bib{CG1986}{article}{
      author={Cole, Brian~J.},
      author={Gamelin, T.~W.},
       title={Representing measures and {H}ardy spaces for the infinite
  polydisk algebra},
        date={1986},
     journal={Proc. London Math. Soc. (3)},
      volume={53},
      number={1},
       pages={112\ndash 142},
      review={\MR{842158}},
}

\bib{HL1932}{article}{
      author={Hardy, G.~H.},
      author={Littlewood, J.~E.},
       title={Some properties of fractional integrals. {II}},
        date={1932},
     journal={Math. Z.},
      volume={34},
      number={1},
       pages={403\ndash 439},
      review={\MR{1545260}},
}

\bib{Harper2020}{article}{
      author={Harper, Adam~J.},
       title={Moments of random multiplicative functions, {I}: {L}ow moments,
  better than squareroot cancellation, and critical multiplicative chaos},
        date={2020},
     journal={Forum Math. Pi},
      volume={8},
       pages={e1, 95},
      review={\MR{4061962}},
}

\bib{HLS1997}{article}{
      author={Hedenmalm, H{\aa}kan},
      author={Lindqvist, Peter},
      author={Seip, Kristian},
       title={A {H}ilbert space of {D}irichlet series and systems of dilated
  functions in {$L^2(0,1)$}},
        date={1997},
     journal={Duke Math. J.},
      volume={86},
      number={1},
       pages={1\ndash 37},
      review={\MR{1427844}},
}

\bib{Olsen2011}{article}{
      author={Olsen, Jan-Fredrik},
       title={Local properties of {H}ilbert spaces of {D}irichlet series},
        date={2011},
     journal={J. Funct. Anal.},
      volume={261},
      number={9},
       pages={2669\ndash 2696},
      review={\MR{2826411}},
}

\bib{OS2012}{article}{
      author={Olsen, Jan-Fredrik},
      author={Saksman, Eero},
       title={On the boundary behaviour of the {H}ardy spaces of {D}irichlet
  series and a frame bound estimate},
        date={2012},
     journal={J. Reine Angew. Math.},
      volume={663},
       pages={33\ndash 66},
      review={\MR{2889706}},
}

\bib{Pushnitski2024}{article}{
      author={Pushnitski, Alexander},
       title={Three families of matrices},
        date={2024},
     journal={Expo. Math.},
      volume={42},
      number={2},
       pages={Paper No. 125546, 13},
      review={\MR{4711020}},
}

\bib{QQ2020}{book}{
      author={Queff\'{e}lec, Herv\'{e}},
      author={Queff\'{e}lec, Martine},
       title={Diophantine approximation and {D}irichlet series},
     edition={second},
      series={Texts and Readings in Mathematics},
   publisher={Hindustan Book Agency, New Delhi; Springer, Singapore},
        date={2020},
      volume={80},
      review={\MR{4241378}},
}

\bib{RS1962}{article}{
      author={Rosser, J.~Barkley},
      author={Schoenfeld, Lowell},
       title={Approximate formulas for some functions of prime numbers},
        date={1962},
     journal={Illinois J. Math.},
      volume={6},
       pages={64\ndash 94},
      review={\MR{137689}},
}

\bib{SS2009}{article}{
      author={Saksman, Eero},
      author={Seip, Kristian},
       title={Integral means and boundary limits of {D}irichlet series},
        date={2009},
     journal={Bull. Lond. Math. Soc.},
      volume={41},
      number={3},
       pages={411\ndash 422},
      review={\MR{2506825}},
}

\bib{SS2016}{incollection}{
      author={Saksman, Eero},
      author={Seip, Kristian},
       title={Some open questions in analysis for {D}irichlet series},
        date={2016},
   booktitle={Recent progress on operator theory and approximation in spaces of
  analytic functions},
      series={Contemp. Math.},
      volume={679},
   publisher={Amer. Math. Soc., Providence, RI},
       pages={179\ndash 191},
      review={\MR{3589675}},
}

\end{biblist}
\end{bibdiv}

\end{document}